\documentclass[11pt]{amsart}
\usepackage[T1]{fontenc}
\usepackage{amsmath,amssymb,mathtools,microtype}
\usepackage[margin=1.08in]{geometry}
\usepackage[colorlinks=true,allcolors=blue]{hyperref}
\newtheorem{theorem}{Theorem}[section]
\newtheorem{lemma}[theorem]{Lemma}
\newtheorem{corollary}[theorem]{Corollary}
\newtheorem{proposition}[theorem]{Proposition}
\theoremstyle{definition}
\newtheorem{example}[theorem]{Example}
\newcommand{\one}{\mathbf 1}
\newcommand{\R}{\mathbb R}
\newcommand{\K}{\mathfrak K}
\newcommand{\Pe}{\mathfrak P}
\newcommand{\tr}{\operatorname{tr}}

\newcommand{\diag}{\operatorname{diag}}

\newcommand{\E}{\mathbb E}
\newcommand{\Prb}{\mathbb P}
\newcommand{\ip}[2]{\langle #1,#2\rangle}
\title[Common projections and simultaneous $K$-closedness]{A square-root gap between simultaneous $K$-closedness\\
and common projections in weighted Hilbert spaces}
\author{Abdul Rab}
\address{Department of Mathematics, Sukkur IBA University}
\date{Research draft}
\begin{document}
\begin{abstract}
Let a subspace of dimension $d$ carry the norms induced by a finite
family of diagonal Hilbert norms. We compare the cost of decomposing
vectors inside the subspace with the least norm of a projection
bounded at every endpoint. For every $d$ we construct $O(d)$
endpoints for which the decomposition comparison is uniformly
bounded for every subfamily and every choice of scales, whereas
each common projection has norm at least $c\sqrt d$ at some endpoint.
Every subfamily containing at most a fixed positive fraction of
the endpoints admits a uniformly bounded common projection.
We prove a matching dimension bound when the restricted norms are
uniformly equivalent after rescaling. A countable direct sum yields
one family with uniform finite-subfamily decomposition estimates
and no uniformly bounded common projection.
\end{abstract}
\maketitle

\section{Introduction}

A projection bounded on both endpoints of a Banach couple sends
each ambient decomposition of a vector in its range to an intrinsic
decomposition. The resulting comparison of $K$-functionals is one
of the basic tools of real interpolation. In the converse direction,
a decomposition estimate permits a different choice for each vector
and each scale. A projection must make all these choices compatible
with one linear map.

This distinction is particularly transparent for the subspaces of
weighted sequences that are constant on each member of a partition.
On one block the range is a line. The common averaging problem in
\cite{blocks} then reduces to finding one scalar functional.
The final section of that paper asks how the optimization changes
when each block has several degrees of freedom. We consider this
question for Hilbert norms. The main example uses a subspace of
$\R^n$ on which the $\ell^1$ norm is large in every Euclidean
direction. The $j$th endpoint discounts only the $j$th coordinate.
This gives an inexpensive way of decomposing sparse ambient vectors,
but the vectors in the subspace cannot be sparse. A common projection,
on the other hand, is tested on each of the discounted coordinates.

Our conventions for the real method follow the work of Lions and
Peetre \cite{LP} and the treatment in \cite{BL}. For interpolation
functors and the geometry of the $K$-functional see \cite{BS,BK}.
The weights here are finite-dimensional changes of measure, a
setting related to the work of Stein and Weiss \cite{SW}, Gilbert
\cite{Gilbert} and Sparr \cite{Sparr}. The subspace constraint is
essential. Comparisons of ambient and intrinsic decompositions occur
for Hardy spaces \cite{Pisier}, for measurable subspaces with
variable exponents , and for adapted sequences
. Those problems impose structure on the admissible
summands. In our example we instead prescribe the spread of every
vector in the range.

For a survey of norm-one projections see Randrianantoanina
\cite{Rand}. The classical projection theorem of Kadets and Snobar \cite{KS}
bounds the norm of a projection onto a $d$-dimensional subspace
of a single normed space by $\sqrt d$. Our result has a different
quantifier: each individual ambient space is Hilbert and has an
orthogonal projection of norm one. The loss occurs because the same
projection must work for all the norms. The number of endpoints
in the lower bound grows with $d$. In particular the construction
does not give a counterexample for a fixed couple.

\section{Decomposition constants}

Let $V$ be a real vector space of finite dimension and let
$X_j=(V,\|\cdot\|_j)$, $1\le j\le m$, be normed spaces.
Fix a nonzero subspace $E$ and write $Y_j$ for $E$ equipped with
the restricted norm. For $1\le s<\infty$, $t_j>0$, define
\[
 K_s(t,x;X)=\inf_{\sum x_j=x}
 \left(\sum_{j=1}^m t_j^s\|x_j\|_j^s\right)^{1/s}.
\]
Use $K_s(t,y;Y)$ when all the summands must lie in $E$. Put
\[
 \K_s=\sup_{t>0,\ 0\ne y\in E}
 \frac{K_s(t,y;Y)}{K_s(t,y;X)},\qquad
 \Pe=\inf_{\substack{T:V\to E\ \mathrm{linear}\\ T|_E=I_E}}
                 \max_j\|T:X_j\to Y_j\|.
\]
The constants for a subfamily indexed by $J$ carry an additional
argument $J$. Applying $T$ to a decomposition gives $\K_s\le\Pe$.

\begin{lemma}\label{powers}
The constants $\K_s$ are independent of $s$ for $1\le s<\infty$.
Moreover $\K_s(J)\le\K_s$ for every nonempty subfamily.
\end{lemma}
\begin{proof}
For $s>1$ and $\lambda_j>0$ with $\sum\lambda_j=1$,
H\"older's inequality gives
\[
 \left(\sum a_j\right)^s
 =\inf_{\lambda}\sum_j \lambda_j^{1-s}a_j^s,\qquad a_j\ge0.
\]
For positive entries choose $\lambda_j$ proportional to $a_j$,
and approximate zero entries by positive ones.
Interchanging the two infima yields
\[
 K_1(t,x;X)=\inf_{\lambda}
 K_s((t_j\lambda_j^{1/s-1})_j,x;X).
\]
This proves $\K_1\le\K_s$. For the reverse inequality write
$s'=s/(s-1)$. For either family $Z=X,Y$ one has
\[
 K_s(t,x;Z)=
 \sup_{\substack{\beta_j>0\\\|\beta\|_{s'}\le1}}
 K_1((t_j\beta_j)_j,x;Z).
\]
Indeed the dual norm of $K_s$ on a functional $f$ equals
$\|(\|f\|_{Z_j^*}/t_j)_j\|_{s'}$ by duality of finite direct
sums and restriction to the summation quotient. Explicitly, the
functional on the direct sum is $(x_j)\mapsto\sum f(x_j)$, so
H\"older gives the upper bound and norming vectors in each
coordinate with scalar H\"older equality give the reverse bound.
For $s=1$ the dual norm is the maximum. Thus every nonzero
functional in the $K_s$ dual ball belongs to the $K_1$ dual ball
with $\beta_j=\|f\|_{Z_j^*}/t_j$, and the reverse inclusion
follows immediately. Duality \cite{Rudin} proves the formula.
It implies $\K_s\le\K_1$.

Finally send the omitted scales to infinity. A decomposition using
only retained indices bounds the costs uniformly. The omitted
summands of minimizing decompositions then tend to zero, and
the retained summands have a convergent subsequence by finite
dimensionality. Its limit gives the opposite inequality to the
trivial upper bound by the restricted infimum. Apply this argument
to both functionals.
\end{proof}

Write $\K$ for the common constant. The following extension property
identifies the choice that the decomposition estimate permits.

\begin{proposition}\label{extension}
The least $C$ such that every $f\in E^*$ admits an extension
$g\in V^*$ satisfying
\[
 \|g\|_{X_j^*}\le C\|f\|_{Y_j^*}\quad(1\le j\le m)
\]
is $\K$. If the extensions can be chosen linearly in $f$, the
least such constant is $\Pe$.
\end{proposition}
\begin{proof}
For $f\ne0$ put $t_j=\|f\|_{Y_j^*}$. Then $|f(y)|\le K_1(t,y;Y)
\le\K K_1(t,y;X)$. Hahn--Banach for the latter sum norm yields
the required extension, since $K_1(t,x;X)\le t_j\|x\|_j$.
Take zero for the zero functional. Conversely a norming functional
for $K_1(t,y;Y)$ has endpoint dual norms at most $t_j$.
Apply its extension to any ambient decomposition to obtain the
comparison with constant $C$. Finally a projection gives a linear
extension by its adjoint. The adjoint of a linear extension is a
projection onto $E$ under the canonical finite-dimensional
identifications, and the endpoint norms are preserved.
\end{proof}

\begin{theorem}\label{upper}
Suppose $E$ has a Euclidean norm $|\cdot|$ and there exist
$b_j>0$ and $D\ge1$ such that
\[
 b_j|y|\le\|y\|_j\le Db_j|y|\quad(y\in E).
\]
If $\dim E=d$, then $\K\le\Pe\le D\sqrt d\,\K$.
For a line one has $\Pe=\K$ for arbitrary endpoint norms.
\end{theorem}
\begin{proof}
For an orthonormal basis $u_1,\ldots,u_d$ extend each coordinate
functional $f_i(y)=\ip{y}{u_i}$ by Proposition~\ref{extension}.
Its extension $g_i$ satisfies $\|g_i\|_{X_j^*}\le\K/b_j$.
Then $Tx=\sum_i g_i(x)u_i$ fixes $E$ and
\[
 \|Tx\|_j\le Db_j\left(\sum_i|g_i(x)|^2\right)^{1/2}
 \le D\sqrt d\,\K\|x\|_j .
\]
Every norm on a line is a scalar multiple of one Euclidean norm.
\end{proof}

\section{A family of diagonal Hilbert norms}

Let $E\subset\R^n$ have dimension $d$ and suppose
\begin{equation}\label{spread}
 \|y\|_1\ge\gamma\sqrt n\,\|y\|_2\qquad(y\in E)
\end{equation}
for $0<\gamma\le1$. For $0<\epsilon\le1$ take $m=n$ and
\begin{equation}\label{norms}
 \|x\|_j^2=\sum_{i\ne j}|x_i|^2+\epsilon |x_j|^2.
\end{equation}
The $\ell^1$ norm in \eqref{spread} is used only to describe
the subspace. All endpoints in \eqref{norms} are Hilbert spaces.

\begin{theorem}\label{gap}
Assume $\gamma\sqrt n>1$ and put $a=\gamma-n^{-1/2}$.
Then
\begin{align}
 \max\{1,a/\sqrt{n\epsilon}\}\le\K
 &\le \frac{\sqrt{n-1+\epsilon^{-1}}}{\gamma\sqrt n},
 \label{Kest}\\
 a\sqrt{\frac{d}{n\epsilon}}\le\Pe
 &\le\epsilon^{-1/2}.\label{Pest}
\end{align}

\end{theorem}
\begin{proof}
For every $y\in E$ and every $j$,
\[
 \gamma\sqrt n\,\|y\|_2\le\|y\|_1
 \le\|y\|_2+\sqrt n\,\|y\|_j .
\]
Hence $a\|y\|_2\le\|y\|_j\le\|y\|_2$.
For arbitrary $x$, weighted Cauchy--Schwarz gives
\[
 \|x\|_1\le\sqrt{n-1+\epsilon^{-1}}\|x\|_j.
\]
For any decomposition $y=\sum x_j$ and $t_*=\min t_j$ we get
\[
 K_1(t,y;Y)\le t_*\|y\|_2
 \le \frac{t_*}{\gamma\sqrt n}\sum_j\|x_j\|_1
 \le\frac{\sqrt{n-1+\epsilon^{-1}}}{\gamma\sqrt n}
       \sum_jt_j\|x_j\|_j .
\]
For the opposite bound take all scales equal to one. Every intrinsic
decomposition costs at least $a\|y\|_2$ and the ambient decomposition
$y=\sum y_je_j$ costs $\sqrt\epsilon\|y\|_1
\le\sqrt{n\epsilon}\|y\|_2$. The comparison constant is always
at least one.

For any projection $T$ onto $E$ let $u_1,\ldots,u_d$ be an
orthonormal basis of $E$ completed to an orthonormal basis of
$\R^n$. The sum of squared column norms is basis independent, so
\[
 \sum_{j=1}^n\|Te_j\|_2^2=\sum_{i=1}^n\|Tu_i\|_2^2\ge d .
\]
Choose $j$ for which $\|Te_j\|_2\ge\sqrt{d/n}$. Since
$\|e_j\|_j=\sqrt\epsilon$ and $Te_j\in E$, this gives the
lower bound in \eqref{Pest}. The Euclidean orthogonal projection
$P_E$ satisfies
$\|P_Ex\|_j\le\|x\|_2\le\epsilon^{-1/2}\|x\|_j$.
\end{proof}

\begin{proposition}\label{small}
For every nonempty $J\subset\{1,\ldots,n\}$ of size $k<\gamma^2 n$,
\[
 \Pe(J)\le(\gamma-\sqrt{k/n})^{-1},
\]
uniformly in $\epsilon$. The projection may be chosen to ignore
every coordinate in $J$.
\end{proposition}
\begin{proof}
Let $R$ restrict to $J^c$. For $y\in E$,
\[
 \gamma\sqrt n\|y\|_2\le\sqrt k\|y\|_2+\sqrt n\|Ry\|_2.
\]
Thus $R|_E$ is injective and its inverse on $R(E)$ has norm at
most $(\gamma-\sqrt{k/n})^{-1}$. If $Q$ denotes orthogonal
projection onto $R(E)$, then $T=(R|_E)^{-1}QR$ fixes $E$.
For $j\in J$, $\|Rx\|_2\le\|x\|_j$ and $\|Tx\|_j\le\|Tx\|_2$.
These estimates prove the assertion.
\end{proof}

For an orthonormal column matrix $U$ with range $E$, the rows of
$U$ form a Parseval frame for $\R^d$. Recovering $y=Uz$ from $Ry$
amounts to recovering $z$ from $RUz$. The preceding construction
uses the least-squares inverse of $RU$, as in the theory of
generalized inverses \cite{Penrose}. The connection between spread
and frame representations is studied in \cite{LV}. Optimal dual
frames for erasures are considered in \cite{LH}. Here the projection
in Proposition~\ref{small} may depend on the entire set $J$.
Theorem~\ref{gap} bounds what happens when one projection must
work for all the single-coordinate discounts.

\section{Existence and sharp order}

The existence of proportional-dimensional Euclidean sections of
$\ell^1_n$ is classical \cite{Kashin}. We include an elementary
Gaussian construction to specify absolute constants. The argument
uses a finite net and two one-dimensional exponential moments.

\begin{lemma}\label{exist}
For each positive integer $d$, taking $n=100d$, there is a
$d$-dimensional subspace satisfying \eqref{spread} with
$\gamma=1/20$.
\end{lemma}
\begin{proof}
Let $G$ be an $n$ by $d$ matrix of independent standard real
Gaussians. A maximal $1/16$-separated subset $\mathcal N$ of
the Euclidean unit sphere in $\R^d$ is a $1/16$-net with at most
$33^d$ points. Indeed the balls of radius $1/32$ about its points
are disjoint up to boundaries and contained in the ball of radius
$33/32$. For a fixed unit vector $u$, the coordinates of $Gu$
are independent standard Gaussians. If $Z$ is one such variable,
\[
 \E e^{Z^2/4}=\sqrt2,\qquad
 \E e^{-2|Z|}\le\sqrt{2/\pi}\int_0^\infty e^{-2s}\,ds
 =1/\sqrt{2\pi}.
\]
By Markov's inequality,
\[
 \Prb(\|Gu\|_2>2\sqrt n)\le(\sqrt2/e)^n,\qquad
 \Prb(\|Gu\|_1<n/4)\le(e^{1/2}/\sqrt{2\pi})^n .
\]
The sum of these bounds times $33^d$ is less than one for
$n=100d$. Thus a realization satisfies both desired inequalities
at all net points. Approximation first gives
$\|G\|_{2\to2}\le 2\sqrt n+\|G\|_{2\to2}/16$,
so $\|G\|_{2\to2}\le(32/15)\sqrt n$.
For any unit vector $v$ choose $u\in\mathcal N$ within $1/16$.
Then
\[
 \|Gv\|_1\ge n/4-\sqrt n\,\|G\|_{2\to2}/16
 \ge 7n/60 .
\]
This proves injectivity and gives
$\|Gv\|_1\ge(7/128)\sqrt n\,\|Gv\|_2$.
Since $7/128>1/20$, the range of $G$ has the required property.
\end{proof}

\begin{corollary}\label{sharp}
For every $d\ge1$ there exist $n=100d$ diagonal Hilbert norms on
$\R^n$ and a $d$-dimensional subspace such that
\[
 \K(J)\le20\sqrt2\quad\text{for every nonempty }J,\qquad
 \Pe\ge\sqrt d/40.
\]
All subfamilies of size at most $n/1600$ have $\Pe(J)\le40$.
The restrictions of the endpoint norms to $E$ are uniformly
equivalent to the Euclidean norm, with constants independent of $d$.
\end{corollary}
\begin{proof}
Use Lemma~\ref{exist} with $\gamma=1/20$ and take $\epsilon=1/n$.
For $n\ge1600$ one has $a\ge1/40$. Apply
Theorem~\ref{gap}, Lemma~\ref{powers} and Proposition~\ref{small}.
For $n<1600$ use identical Euclidean endpoints and any
$d$-dimensional subspace. Then $\Pe=\K=1$ and $\sqrt d/40<1$.
\end{proof}

Together with Theorem~\ref{upper}, this proves that the exponent
$1/2$ in the estimate for $\Pe/\K$ is optimal under uniform
Euclidean equivalence. For large $d$ the same example shows that
a fixed positive fraction of the endpoints can be handled
simultaneously at bounded cost, whichever fraction of that size
is selected.

\section{A countable family of weighted sequence spaces}

We give a single example in which there is no projection with a
uniform bound over the family. Choose integers $d_k\to\infty$
with $d_k\ge16$. Let $B_k$ be disjoint blocks of size $n_k=100d_k$
and choose $E_k$ as in Lemma~\ref{exist}. On their union define
$X_j=\ell^2(w_j)$, $j\in\mathbb N$. On block $B_k$, if
$j\le n_k$, put weight $1/n_k$ at coordinate $j$ and weight one
elsewhere. If $j>n_k$ use weight one throughout the block.
Let $\mathcal E$ be the space of all sequences with restriction
to $B_k$ in $E_k$ for every $k$, and put $Y_j=X_j\cap\mathcal E$.
Each $Y_j$ is closed by continuity of finite coordinate restrictions.
On $\mathcal E$ each block norm is between $1/40$ and one times
the Euclidean norm. Thus all $Y_j$ have the same underlying
vector space, the Hilbert sum of the $E_k$.

\begin{theorem}\label{infinite}
For every finite nonempty set $J$ of endpoints, every positive
scale vector and every $1\le s<\infty$,
\[
 K_s(t,y;Y_J)\le20\sqrt2\, K_s(t,y;X_J)
 \qquad(y\in\textstyle\sum_{j\in J}Y_j).
\]
There is no linear map on the algebraic sum of all $X_j$ which
fixes every $Y_j$, maps each $X_j$ into $Y_j$ and has uniformly
bounded endpoint norms.
\end{theorem}
\begin{proof}
On each block the upper estimate in the proof of
Theorem~\ref{gap} for $K_1$ still applies with extra Euclidean
endpoints, because $\|x\|_1\le\sqrt{n_k}\|x\|_2$ there.
Lemma~\ref{powers} gives the same block estimate for $K_2$.
For the global quadratic functional one has
\[
 K_2(t,y;X_J)^2=\sum_k K_2(t,y|_{B_k};X_{J,k})^2,
\]
where $X_{J,k}$ denotes the restricted family. Restricting a
decomposition gives one inequality. Conversely choose minimizing
decompositions on all blocks. Their total squared cost is finite
by the first inequality, so each assembled summand belongs to
its endpoint since $t_j>0$. The same proof works for $Y_J$.
Summing proves the asserted estimate at $s=2$.

For completeness the identities of Lemma~\ref{powers} remain valid
for these infinite-dimensional finite families. The kernel of the
summation map on the finite direct sum of endpoint spaces is closed
by coordinatewise convergence. Thus its quotient norm is $K_s$.
A functional on the quotient pulls back to its endpoint restrictions
with dual norm the $\ell^{s'}$ norm of their scaled norms, by the
same calculation using approximate norming vectors. If one restriction
vanishes, choose positive upper bounds for the scaled norms after
first multiplying the functional by $1-\xi$, then let $\xi\downarrow0$.
This justifies the supremum formula with strictly positive scales.
The infimum identity uses only scalar H\"older. Hence the estimate
holds at every stated $s$.

If a common map existed with uniform bound $M$, embed a vector
supported on $B_k$, apply the map, then restrict to $B_k$.
This gives a projection onto $E_k$ because every supported vector
from $E_k$ is fixed. The embedding and restriction have norm one
at each endpoint, so the first $n_k$ norms of this projection
are bounded by $M$. Corollary~\ref{sharp} gives
$M\ge\sqrt{d_k}/40$ for all $k$, a contradiction.
\end{proof}

\begin{corollary}
For every pair $i,j$, $0<\theta<1$ and $0<l\le\infty$ one has
\[
 (Y_i,Y_j)_{\theta,l}=(X_i,X_j)_{\theta,l}\cap\mathcal E
\]
with comparison constant at most $20\sqrt2$ for the usual sum
$K$-functional.
\end{corollary}
\begin{proof}
If $y\in(X_i+X_j)\cap\mathcal E$, restrict a decomposition to
each block. The block quadratic comparison at scales $(1,1)$
bounds the sum of the intrinsic squared costs by a constant times
the ambient squared cost. Assembling the block minimizers shows
$y\in Y_i+Y_j$. Now apply Theorem~\ref{infinite} and the reverse
comparison of constant one at $(1,t)$. Multiply by $t^{-\theta}$
and take the $L^l(dt/t)$ quasi-norm, with the supremum for
$l=\infty$. Only monotonicity is used, including in the quasi-normed
range discussed in \cite{Holmstedt}.
\end{proof}

\section{Computing the finite-block projection constant}

For the finite-dimensional problem let $U$ be an $n$ by $d$
matrix of full column rank with range $E$, and let
$W_j=\diag(w_{j1},\ldots,w_{jn})$ be positive diagonal matrices.
Write $G_j=U^\top W_jU$. Every projection onto $E$ has the form
$UL$ with $LU=I_d$. Indeed the coordinates of $Tx$ in the basis
of columns of $U$ determine $Lx$. Write $l_i$ for the columns of
$L$ and $u_i^\top$ for the rows of $U$.

\begin{proposition}\label{dual}
The number $\Pe^2$ is the smallest $\tau$ such that $LU=I_d$ and
\[
 \begin{pmatrix}
 \tau G_j^{-1}&L\\ L^\top&W_j
 \end{pmatrix}\succeq0\qquad(1\le j\le m).
\]
For positive definite $d$ by $d$ matrices $H_j$ satisfying
$\sum_j\tr(H_jG_j^{-1})=1$ put $A_i=\sum_j H_j/w_{ji}$.
On the space of real $d$ by $d$ matrices define
\[
 \mathcal M_H(Z)=\sum_{i=1}^n A_i^{-1}Z u_i u_i^\top.
\]
Then
\begin{equation}\label{matrix}
 \Pe^2=\sup_H \tr\left(\mathcal M_H^{-1}(I_d)\right).
\end{equation}
\end{proposition}
\begin{proof}
The squared endpoint norm equals the largest eigenvalue of
$G_j^{1/2}LW_j^{-1}L^\top G_j^{1/2}$, by substituting
$W_j^{1/2}x$ in the norm quotient. The Schur complement gives
the displayed matrix constraint, a semidefinite program in the
sense of \cite{VB,Boyd}. A minimum exists since the constraint
at one endpoint bounds $L$ on each bounded sublevel set.

Temporarily allow positive semidefinite $H_j$ with the same
normalization. This set is compact as each $G_j^{-1}$ is positive
definite. For fixed $L$ the maximal squared endpoint norm is
\[
 \max_H\sum_j\tr(H_j LW_j^{-1}L^\top)
 =\max_H\sum_i l_i^\top A_i l_i.
\]
Indeed the upper bound follows from the matrix constraint and
normalization. Equality is obtained by putting all mass at a
maximizing endpoint with $H_j=G_j^{1/2}vv^\top G_j^{1/2}$
for a unit top eigenvector $v$. The objective is continuous,
linear in $H$ and convex in $L$, so Sion's minimax theorem
\cite{Sion} interchanges the maximum and the infimum over $LU=I_d$.
The resulting infimum as a function of $H$ is concave, being an
infimum of affine functions \cite{Rock}. Mixing any semidefinite
tuple with a fixed positive definite feasible tuple in proportion
$\xi$ gives value at least $1-\xi$ times its original value by
nonnegativity. Thus the supremum over positive definite tuples
suffices, even if the optimum occurs only on the boundary.

For such a tuple, $\mathcal M_H$ is positive definite in the
Frobenius inner product since
\[
 \ip{\mathcal M_H(Z)}{Z}_F
 =\sum_i (Zu_i)^\top A_i^{-1}(Zu_i)>0\quad(Z\ne0),
\]
using that the $u_i$ span $\R^d$. Set $Z=\mathcal M_H^{-1}(I_d)$
and $l_i=A_i^{-1}Zu_i$. Then $\sum l_i u_i^\top=I_d$.
For perturbations $h_i$ with $\sum h_i u_i^\top=0$ the cross term
$\sum h_i^\top A_i l_i=\sum h_i^\top Zu_i$ vanishes.
The added quadratic cost is nonnegative, proving minimality.
The minimal value equals $\ip{Z}{I_d}_F=\tr Z$, which proves
\eqref{matrix}.
\end{proof}

For $d=1$ and $U=\one$ with probability weights, $G_j=1$ and
the formula becomes
\[
 \Pe^2=\sup_{\lambda_j>0,\ \sum\lambda_j=1}
 \left(\sum_i\left(\sum_j\lambda_j/w_{ji}\right)^{-1}\right)^{-1}.
\]
This is the Hilbert case of the scalar formula in \cite{blocks}.

\begin{example}[Two contrasts on three categories]
The below, equal and above categories of a discrete quantile
forecast \cite{audit} give a simple example of a two-dimensional
contrast space. Consider scores in
$E=\{x\in\R^3:\one^\top x=0\}$ with the three diagonal norms
of \eqref{norms}. For this symmetric family the optimal common
projection is $T=I-\one\one^\top/3$. Indeed conjugating by a
coordinate permutation preserves the maximum endpoint norm and
the property of fixing $E$ with range in $E$. Averaging these
conjugates gives a permutation-invariant projection. Every projection
has form $I-v\one^\top$ with $\one^\top v=1$, so invariance
forces $v=\one/3$.

For a positive diagonal $W$ the Euclidean conjugate is
$I-ab^\top$ with $a=W^{1/2}\one/3$, $b=W^{-1/2}\one$ and
$b^\top a=1$. In an orthonormal basis beginning with $a/\|a\|_2$,
write $b=(1/\|a\|_2,\beta,0)$. The conjugate sends
$(x,y,z)$ to $(-\|a\|_2\beta y,y,z)$, giving squared norm
$\|a\|_2^2\|b\|_2^2$. Hence
\[
 \Pe^2=(2+\epsilon)(2+\epsilon^{-1})/9.
\]
The weights here describe penalties on category scores. No
statistical validity claim about the audit follows from this example.
\end{example}

\section{Further questions}
Theorem~\ref{upper} uses a single Euclidean norm on the range
that is comparable, after rescaling, to all restricted norms.
It would be useful to determine the best possible dependence on
their relative distortion. Another question concerns the number of
endpoints needed to obtain a prescribed ratio $\Pe/\K$.
The construction uses $100d$ endpoints and Proposition~\ref{small}
rules out a comparable gap on small subfamilies of this example.
It leaves the optimal dependence on the number of endpoints
undetermined for general diagonal families.

\section*{Use of generative artificial intelligence}
OpenAI's ChatGPT assisted with the literature search, formulation
of the results, development of the arguments, writing of the
manuscript and preparation of the \LaTeX{} source.


\begin{thebibliography}{99}

\bibitem{LP} J.-L. Lions and J. Peetre, Sur une classe d'espaces
d'interpolation, \emph{Publ. Math. Inst. Hautes \'Etudes Sci.}
\textbf{19} (1964), 5--68.
\bibitem{BL} J. Bergh and J. L\"ofstr\"om,
\emph{Interpolation Spaces. An Introduction},
Grundlehren der mathematischen Wissenschaften 223,
Springer, Berlin, 1976.
\bibitem{BS} C. Bennett and R. Sharpley,
\emph{Interpolation of Operators}, Pure and Applied Mathematics 129,
Academic Press, 1988.
\bibitem{BK} Yu. A. Brudnyi and N. Ya. Krugljak,
\emph{Interpolation Functors and Interpolation Spaces}, Vol. I,
North-Holland, Amsterdam, 1991.
\bibitem{SW} E. M. Stein and G. Weiss, Interpolation of operators with
change of measures, \emph{Trans. Amer. Math. Soc.} \textbf{87}
(1958), 159--172.
\bibitem{Gilbert} J. E. Gilbert, Interpolation between weighted $L^p$-spaces,
\emph{Ark. Mat.} \textbf{10} (1972), 235--249.
\bibitem{Sparr} G. Sparr, Interpolation of weighted $L_p$-spaces,
\emph{Studia Math.} \textbf{62} (1978), 229--271.
\bibitem{Pisier} G. Pisier, Interpolation between $H^p$ spaces and
noncommutative generalizations. I, \emph{Pacific J. Math.}
\textbf{155} (1992), 341--368.
\bibitem{Rand} B. Randrianantoanina, Norm one projections in Banach spaces,
\href{https://arxiv.org/abs/math/0110171}{arXiv:math/0110171} (2001).
\bibitem{KS} M. I. Kadets and M. G. Snobar, Some functionals over
a compact Minkovskii space, \emph{Math. Notes} \textbf{10} (1971), 694--696.
\bibitem{Rudin} W. Rudin, \emph{Functional Analysis}, 2nd ed.,
McGraw-Hill, New York, 1991.
\bibitem{Penrose} R. Penrose, A generalized inverse for matrices,
\emph{Proc. Cambridge Philos. Soc.} \textbf{51} (1955), 406--413.
\bibitem{LV} Y. Lyubarskii and R. Vershynin, Uncertainty principles
and vector quantization, \href{https://arxiv.org/abs/math/0611343}{arXiv:math/0611343}.
\bibitem{LH} J. Lopez and D. Han, Optimal dual frames for erasures,
\emph{Linear Algebra Appl.} \textbf{432} (2010), 471--482.
\bibitem{Kashin} B. S. Kashin, Diameters of some finite-dimensional sets
and classes of smooth functions, \emph{Math. USSR-Izv.} \textbf{11}
(1977), 317--333.
\bibitem{Holmstedt} T. Holmstedt, Interpolation of quasi-normed spaces,
\emph{Math. Scand.} \textbf{26} (1970), 177--199.
\bibitem{VB} L. Vandenberghe and S. Boyd, Semidefinite programming,
\emph{SIAM Rev.} \textbf{38} (1996), 49--95.
\bibitem{Boyd} S. Boyd and L. Vandenberghe, \emph{Convex Optimization},
Cambridge University Press, Cambridge, 2004.
\bibitem{Sion} M. Sion, On general minimax theorems,
\emph{Pacific J. Math.} \textbf{8} (1958), 171--176.
\bibitem{Rock} R. T. Rockafellar, \emph{Convex Analysis},
Princeton University Press, Princeton, 1970.

\end{thebibliography}
\end{document}